\documentclass[11 point, a4paper, reqno]{amsart}
\usepackage[english]{babel}
\usepackage{amsthm, fullpage}
\usepackage{graphicx}
\usepackage{amsfonts}
\usepackage{amsopn}
\usepackage{amsmath, amsfonts, amssymb, amscd, amsthm}
\usepackage{enumitem}
\usepackage{yhmath}
\usepackage{setspace}
\usepackage{mathtools}
\usepackage[all]{xy}
\usepackage{accents}
\usepackage{url}
\usepackage{mathrsfs}

\newtheorem{theorem}{Theorem}[section]
\newtheorem{lemma}[theorem]{Lemma}
\newtheorem{proposition}[theorem]{Proposition}

\theoremstyle{definition}

\theoremstyle{remark}
\newtheorem{remark}[theorem]{Remark}
\theoremstyle{example}

\theoremstyle{note}

\numberwithin{equation}{section}

\DeclareMathOperator{\Hom}{Hom}

\DeclareMathOperator{\Ind}{Ind}

\DeclareMathOperator{\GL}{GL}
\DeclareMathOperator{\SL}{SL}
\DeclareMathOperator{\Ker}{Ker}

\usepackage{comment}

\usepackage{mathabx}

\newcommand{\C}{\mathbb{C}} 

\begin{document}
\title{Distinguished self-dual representations of metaplectic $\GL(2)$}
\author{Ila Ahmad} 
\address{Ila Ahmad\\
Department of Mathematics\\
IISER Bhopal\\
Bhopal, Madhya Pradesh 462066, India}
\email{ila23@iiserb.ac.in}

\author{Kumar Balasubramanian} 
\address{Kumar Balasubramanian\\
Department of Mathematics\\
IISER Bhopal\\
Bhopal, Madhya Pradesh 462066, India}
\email{bkumar@iiserb.ac.in}

\author{Sanjeev Kumar Pandey} 
\address{Sanjeev Kumar Pandey\\
Department of Mathematics\\
IISER Bhopal\\
Bhopal, Madhya Pradesh 462066, India}
\email{sanjeevpandey@iiserb.ac.in}

\author{Varsha Vasudevan} 
\address{Varsha Vasudevan\\
Department of Mathematics\\
IISER Bhopal\\
Bhopal, Madhya Pradesh 462066, India}
\email{varsha23@iiserb.ac.in}

\keywords{Metaplectic group, genuine representation, distinguished representation, self-dual representation, sign}
\subjclass{Primary: 11F70, 22E50}
\maketitle

\begin{abstract} Let $F$ be a non-Archimedean local field of characteristic zero and suppose that $-1\in (F^{\times})^{2}$. Let $G=\GL(2,F)$ and $\widetilde{G}=\widetilde{\GL}(2,F)$ be the metaplectic double cover of $G$. Let $\rho$ be an irreducible smooth admissible genuine self-dual and distinguished representation of $\widetilde{G}$. In this paper, we prove that $\rho$ is orthogonal.
\end{abstract}

\section{Introduction} Let $F$ be a non-Archimedean local field of characteristic zero. Let $\mathfrak{o}$ be the ring of integers in $F$ and $\mathfrak{p}$ be the unique maximal ideal in $\mathfrak{o}$. Let $k_{F}$ be the finite residue field of order $q$. For $n\geq 2$, we let $\mu_{n}$ denote the $n$-th roots of unity in $F^{\times}$. Throughout, we assume that characteristic of $k_{F}$ is odd and $-1\in (F^{\times})^{2}$. Let $\widetilde{G}=\widetilde{\GL}(2,F)$ be ``the" metaplectic double cover of $G=\GL(2,F)$. Let $(\rho,V)$ be an irreducible smooth admissible complex representation of $\widetilde{G}$. We let $(\rho^{\vee}, V^{\vee})$ denote the smooth dual or the contragredient of $(\rho,V)$. Suppose that $\rho\simeq \rho^{\vee}$, using Schur's Lemma, it follows that there exists a non-degenerate $\widetilde{G}$-invariant bilinear form on $V$ which is unique up to scalars. It is easy to see that this bilinear form is either symmetric or skew-symmetric. Accordingly, we set
\begin{equation*}
\varepsilon{(\rho)} =
\begin{cases}
\;\;\;1 & \text{if the form is symmetric}\\
-1 & \text{if the form is skew-symmetric}
\end{cases}
\end{equation*}
which we call the (ordinary) sign of $\rho$. We call the representation $\rho$ to be orthogonal or symplectic depending on whether $\varepsilon(\rho)=1$ or $-1$. \\

The sign of an irreducible self-dual representation is well understood in the case of connected compact Lie groups and for certain classes of finite groups of Lie type. For a connected compact Lie group, the sign can be determined from the dominant weight attached to the representation. For finite groups of Lie type, computing the sign (also called Frobenius-Schur indicator) uses the character of the representation and one requires an understanding of the conjugacy classes \cite{Gow[2]}. In \cite{Pra[1]}, Prasad developed an elegant method for computing the sign for ``generic" representations of such groups. His method enabled him to determine the sign for representations of several classical groups of Lie type avoiding tedious conjugacy class computations. In \cite{Pra[2]}, he extended his method for reductive $p$-adic groups. There has been a lot of progress in understanding the sign for certain classes of representations of reductive $p$-adic groups (\cite{Kum[1]}, \cite{Kum[2]} and \cite{Kum[3]}). There is not much known about the sign in the context of metaplectic groups. In a very recent work \cite{I-K-S-V}, such a study has been initiated for certain classes of representations of the metaplectic double cover of $\SL(2,F)$. \\

The technique of Prasad works only for generic representations of a $p$-adic group. In this case, a multiplicity one result of Shalika \cite{Shalika} enables one to implement the method of Prasad for computing  the sign. In the context of covering groups, such multiplicity one results for generic representations may not always hold. However, there is a certain analogous multiplicity one result for $\widetilde{G}$ due to Gelbart-Howe-Piatetski-Shapiro \cite{Gelbart-Howe-Shapiro}. This motivates the question considered in this article.\\

In this paper, we determine the sign for a genuine self-dual and distinguished representation (defined later) of $\widetilde{G}$ under the assumption that $-1\in (F^{\times})^{2}$. To be precise, we prove the following:\\

\begin{theorem}[Main Theorem]  
Let $(\rho, V)$ be an irreducible smooth admissible genuine self-dual representation of $\widetilde{G}$. Suppose also that $\rho$ is distinguished and $-1\in (F^{\times})^{2}$. Then $\rho$ is orthogonal.\end{theorem}

The paper is organized as follows. In Section~\ref{preliminaries}, we discuss some basic preliminaries that we need. We also recall a result of Rodier on compact approximation of Whittaker models, a trick of Prasad to compute the sign and certain  multiplicity one results of Gelbart-Howe-Piatetski-Shapiro and Szpruch. We mention certain facts about representations of $\widetilde{G}$ and a result on dualizing involution on $\widetilde{G}$. In Section~\ref{Adapting Rodier's compact approximation to cover}, we extend the compact approximation construction of Rodier to the set up of $\widetilde{G}$. We prove the main result in Section~\ref{main-theorem}.

\section{preliminaries}\label{preliminaries}

In this section, we set up some preliminaries that we need and record a few results which will be used. Throughout, we let $F$ be a non-Archimedean local field of characteristic zero. We write $\mathfrak{o}$ for the ring of integers in $F$, $\mathfrak{p}$ for the unique maximal ideal in $\mathfrak{o}$ and $\varpi$ for the generator of $\mathfrak{p}$. We write $k_{F}$ for the finite residue field of order $q$ and assume that characteristic of $k_{F}$ is odd. For $n\geq 2$, we let $\mu_{n}$ denote the $n$-th roots of unity in $F^{\times}$. We also assume that $-1\in  (F^{\times})^{2}$. 

\subsection{Quadratic Hilbert symbol and its properties}

Let $F^{\times}$ be the group of non-zero elements in $F$ and let $\mu_{2}=\{\pm 1\}$. We recall the definition and some fundamental properties of the quadratic Hilbert symbol that we will need. The quadratic Hilbert symbol is a map

\[\langle \, , \, \rangle: F^{\times}\times F^{\times}\rightarrow \mu_{2}\] defined by

\[\langle a,b\rangle = \begin{cases} +1, \text{ if } z^{2}-ax^{2}-by^{2}=0 \text{ has a non-trivial solution in } F^{3}\\
-1, \text{ otherwise }\end{cases}.\]

The following basic properties of the quadratic Hilbert symbol are used in several computations throughout this work. We record them in the proposition below.

\begin{proposition}\label{properties of the Hilbert symbol} The Hilbert symbol satisfies

\begin{enumerate}
\item[\emph{1)}] $\langle a,b\rangle = \langle b,a\rangle$ and $\langle a,c^{2}\rangle=1$.
\item[\emph{2)}] $\langle a,-a\rangle=1$ and $\langle a,1-a\rangle=1$ if $a\neq 1$.
\item[\emph{3)}] $\langle aa',b\rangle= \langle a,b \rangle \langle a',b \rangle$.
\item[\emph{4)}] $\langle a,b\rangle = \langle a,-ab\rangle = \langle a,(1-a)b\rangle$.
\item[\emph{5)}] If $\langle a,b\rangle = 1$ for all $a\in F^{\times}$, then $b\in (F^{\times})^{2}$.
\item[\emph{6)}] $\langle \alpha, \beta \rangle \langle - \alpha^{-1} \beta, \alpha + \beta \rangle=1$. 
\end{enumerate}
\end{proposition}

For 1)-5), we refer to Chapter 3, Section 1 in \cite{Ser}. For 6), take  $a = - \beta \alpha^{-1}$ and $b = \alpha$ in 4) above.

\subsection{The metaplectic double cover of $\GL(2,F)$}   Throughout, we write $G=\GL(2,F)$ and $\widetilde{G}=\widetilde{\GL}(2,F)$ for the  metaplectic double cover of $G$. In this section, we recall the definition of $\widetilde{G}$ and record a few basic facts about it. 
\smallskip

Let $\mu_{2}=\{\pm 1\}$ and $\langle \, , \, \rangle$ be the quadratic Hilbert symbol on $F$. The first explicit construction of a metaplectic double cover of $G$ was given by Kubota in \cite{Kub} by concretely describing a $2$-cocyle with values in $\mu_{2}$. For $g_{1}, g_{2}, r\in G$, the following simpler version of the Kubota cocycle $c: G\times G \rightarrow \mu_2$ defined as
$$
c(g_1, g_2)= \left<\frac{X(g_1g_2)}{X(g_1)},  \frac{X(g_1g_2)}{\det(g_1)X(g_2)}\right>,
$$
where
$$
X(r)= \begin{cases} r_{21}& \text{if}\; r_{21}\neq 0\\r_{22} &\text{otherwise}
\end{cases}
$$
was given by Kazhdan and Patterson in \cite{KazPat[2]}. We take $\widetilde{G}$ to be the central extension of $G$ by $\mu_{2}$ determined by the $2$-cocycle $c$. Since $G$ and $\mu_{2}$ are locally compact groups, Mackey's theorem (see Theorem 2 in \cite{Mac}) implies that $\widetilde{G}$ is a locally compact topological group and defines a topological central extension of $G$ by $\mu_{2}$. The group $\widetilde{G}$ constructed above is called ``the" metaplectic double cover of $G$. It is known that the topology on $\widetilde{G}$ has a neighborhood base at the identity consisting of compact open subgroups (see the paragraph below Theorem 2.2 in \cite{Gel}). Let $p:\widetilde{G}\rightarrow G$ be the projection of $\widetilde{G}$ onto $G$. For any subset $X$ of $G,$ we denote its inverse image under $p$ in $\widetilde{G}$ by $\widetilde{X}$. A map $\ell: G\rightarrow \widetilde{G}$ is called a \textit{section} if $p\circ \ell = 1_{G}$. Given a subgroup $H$ of $G$, we say that $\widetilde{G}$ \textit{splits} over $H$ if there exists a homomorphism $h: H\rightarrow \widetilde{G}$ such that $p\circ h =1_{H}$. Let $Z$ denote the center of $G$. It is easy to see that $\widetilde{G}$ splits over $Z^2$ and $\widetilde{Z^2}$ is the center of $\widetilde{G}$.  Let $\ell: G\rightarrow \widetilde{G}$ be the map $\ell(g)=(g,1)$. We refer to $\ell$ as the natural or preferred section. 

\begin{remark} Let $H=\SL(2,F)$. Throughout, we take $\widetilde{H}=\widetilde{\SL}(2,F)$ to be the central extension of $H$ by $\mu_{2}$ with respect to the restriction of the above $2$-cocyle $c$ to $H\times H$.  
\end{remark}

\subsection{A multiplicity one result of Gelbart-Howe-Piatetski-Shapiro}\label{GHS result}

In this section, we recall a certain multiplicity one result (\cite{Gelbart-Howe-Shapiro}) of Gelbart-Howe-Piatetski-Shapiro for representations of the metaplectic double cover of $\GL(2,F)$. Throughout, we let $G=\GL(2,F)$ and $\widetilde{G}=\widetilde{\GL}(2,F)$. Before we state the result, we set up some more notations and introduce the notion of a genuine and distinguished representation of $\widetilde{G}$. We let $Z$ denote the center of $G$ and $U$ denote the subgroup of upper triangular unipotent matrices in $G$. We write $\widetilde{Z^{2}}$ for the center of $\widetilde{G}$. For $(\rho, V)$ an irreducible smooth admissible representation of $\widetilde{G},$ we write $\omega_{\rho}$ for the central character of $\rho$. A representation $(\rho,V)$ of $\widetilde{G}$ is called a \textit{genuine} representation if it does not factor through $\mu_2$ under the projection $p$ of $\widetilde{G}$ onto $G$. Let $\psi$ be a fixed non-trivial additive character of $F$. Let $\tilde{\psi}$ be the character of $\widetilde{U}$ given by $\tilde{\psi}(u, \epsilon) =\epsilon \psi(u)$. Let $\mu$ be a genuine character of $\widetilde{Z}$ which extends $\omega_\rho$,  i.e., 
$$\rho(z) v = \mu(z)v,$$ for $z \in \widetilde{Z^2}$ and $v \in V$. Let $\tilde{\psi}^{*}$ be the character of $\widetilde{Z} \widetilde{U}$ defined by 
$$\tilde{\psi}^{*}(xu) = \mu(x) \tilde{\psi}(u),$$ for $x \in \widetilde{Z}$ and  $u \in \widetilde{U}$. Let $f : V \to \mathbb{C}$ be a linear functional such that $$f(\rho(xu)v) = \tilde{\psi}^{*}(xu) f(v), \quad \text{ for } x \in \widetilde{Z}, u \in \widetilde{U}, v \in V.$$ Then $f$ is called a $(\tilde{\psi}, \mu)$-Whittaker functional for $(\rho, V)$. We shall denote the space of $(\tilde{\psi}, \mu)$-Whittaker functionals for $(\rho, V)$ by $\Hom_{\widetilde{Z} \widetilde{U}}( \rho, \tilde{\psi}^{*}).$ We have the following multiplicity one result due to Gelbart-Howe-Piatetski-Shapiro.

\begin{theorem}[Gelbart-Howe-Piatetski-Shapiro]\label{Multiplicity-result-Gelbart-Howe-Shapiro}
   The space of linear functionals $f$ on $V$ such that $$f(\rho (x u )v) = \tilde{\psi}^{*}( x u ) f(v), \quad \text{  for } x \in \widetilde{Z}, u \in \widetilde{U}, v \in V$$ is at most one dimensional.
\end{theorem}
We record a few important facts in the following remark.

\begin{remark} \hfill \\
    \begin{enumerate}
        \item[a)] Suppose that $(\rho, V)$ is a genuine representation of $\widetilde{G}$. Then there exists at least one character $\mu$ of $\widetilde{Z}$ extending $\omega_\rho$  such that $(\rho, V)$ admits a non-zero $(\tilde{\psi}, \mu)$-Whittaker functional. \\

        \item[b)] If there exists a unique character $\mu$ of $\widetilde{Z}$ which extends $\omega_\rho$ such that $(\rho, V)$ admits a non-zero $(\tilde{\psi}, \mu)$-Whittaker functional, $(\rho, V)$ is said to be a \textit{distinguished} representation of $\widetilde{G}$. \\

        \item[c)] Let $(\rho, V)$ be a distinguished representation of $\widetilde{G}$. Then we clearly have  $\Hom_{\widetilde{U}}(\rho, \tilde{\psi}) \neq 0.$ Consequently, $\rho$ is a \textit{generic} representation of $\widetilde{G}$. 
    \end{enumerate} 
\end{remark}

\subsection{Dualizing involution on $\widetilde{\GL}(2,F)$}\label{Dualizing-involution-GL(2)}

Throughout this section, we let $G=\GL(2,F)$ and $\widetilde{G}=\widetilde{\GL}(2,F)$. We recall a result about dualizing involutions on $\widetilde{G}$ that we need later.  Let $\tau: G\rightarrow G$ be the map given by $g \mapsto w_{0} ~^{\top}g w_{0},$ where $\top$ denotes the transpose and $w_0 = \begin{bmatrix}
    0 & 1 \\
    1 & 0
\end{bmatrix}$. Clearly, $\tau$ is an anti-automorphism of $G$ such that $\tau^{2}=1$. Consider the map 
$\sigma : \widetilde{G} \to \widetilde{G}$ defined by
\[
\sigma(\tilde{h}) 
= \left( 
\begin{bmatrix}
\Delta(h) & 0 \\
0 & -\Delta(h)
\end{bmatrix}, 1
\right) 
\tilde{h}^{-1} 
\left(
\begin{bmatrix}
1 & 0 \\
0 & -1
\end{bmatrix}, 1
\right),
\]
where $\tilde{h}=(h, \epsilon) \in \widetilde{G}$ and $\Delta(h) = \det(h).$ It was proved in \cite{Kumar-Ajit} that $\sigma$ is a lift of $\tau$  and it is a duality involution on $\widetilde{G}$. We state it below for clarity. 

\begin{theorem}[Balasubramanian-Bhand]\label{dualizing involution sigma} Let $\pi$ be an irreducible smooth admissible genuine representation of $\widetilde{G}$. Then 
\[\pi^{\sigma}\simeq \pi^{\vee}.\]
\end{theorem}
Before we continue further, we make a simple observation about the involution $\sigma$. Let $Z$ be the center of $G$ and $U$ be the subgroup of upper triangular unipotent matrices in $G$. Let $\widetilde{Z}$ and $\widetilde{U}$ be the inverse image of $Z$ and $U$ under the projection $p:\widetilde{G}\rightarrow G$. 

\begin{lemma}\label{sigma fixes U tilde and Z tilde} We have 
\begin{enumerate}
\item[\emph{i)}] $\sigma(x)= x$, for all $x\in \widetilde{Z}$.
\item[\emph{ii)}] $\sigma(u)= u$, for all $u\in \widetilde{U}$.
\end{enumerate} 
\end{lemma}

\begin{proof}
   The proof follows from direct computations.
\end{proof}

\begin{remark} For each $\alpha \in F^{\times}$ and $\tilde{h}\in \widetilde{G}$, let \begin{equation*}\label{definiton of sigma-alpha}\sigma_{\alpha}(\tilde{h})=\langle \alpha, \Delta(h)\rangle ~\sigma(\tilde{h}).\end{equation*} 
It can be shown (see \cite{Kumar-Ajit}) that $\sigma_{\alpha}$ is also a dualizing involution, i.e., $\pi^{\sigma_{\alpha}}\simeq \pi^{\vee}$.  
\end{remark}

\subsection{Some facts about representations of $\widetilde{\GL}(2,F)$}\label{Shiv-Dipendra-results}

In this section, we recall a few facts related to representations of $\widetilde{G} = \widetilde{\GL}(2,F)$ following \cite{Shiv-Dipendra}. 
Let $\widetilde{H}=\widetilde{\SL}(2,F)$ denote the metaplectic double cover of $\SL(2, F)$. The center of the group $\widetilde{H}$ is $\{(\pm I_2, \epsilon): \epsilon \in \mu_{2}\}$. Let $\pi$ be an irreducible smooth admissible and genuine representation of $\widetilde{H}$. Let $Z$ denote the center of $\GL(2,F)$ and $\nu$ be a genuine character of $\widetilde{Z}$ such that it extends the central character $\omega_{\pi}$. Then 
 \[\rho = {\Ind}_{\widetilde{Z}\widetilde{H}}^{\widetilde{G}}(\nu \pi)\] is an irreducible admissible genuine representation of $\widetilde{G}.$ Also, every irreducible admissible genuine representation of $\widetilde{G}$ arises in this way. Moreover, the restriction of $\rho$ to $\widetilde{Z} \widetilde{H}$ is multiplicity free and we have 
\begin{equation}\label{restriction-pi-tilde-Z-tilde-SL(2)-tilde}
\rho|_{\widetilde{Z}\widetilde{H}} = \bigoplus_{x \in F^\times / (F^\times)^2} (\nu \pi)^x.
\end{equation}
Here $(\nu \pi)^{x}$ denotes the conjugate of the representation $\nu\pi$ by $\begin{bmatrix}
    x & 0 \\
    0 & 1
\end{bmatrix}.$

\subsection{Self-dual representation and its sign}\label{sign of a rep} In this section, we briefly discuss the notion of sign for a self-dual representation. 
Let $G$ be an $\ell$-group and $(\rho,V)$ be an irreducible smooth admissible complex representation of $G$. We write $(\rho^{\vee}, V^{\vee})$ for the smooth dual or contragredient of $(\rho,V)$ and $\langle \, , \, \rangle$ for the canonical pairing on $V \times V^{\vee}$ given by evaluation. It is easy to see that $\langle \, , \, \rangle$ is non-degenerate and $G$-invariant. Suppose that $\rho\simeq \rho^{\vee}$. Let $t: (\rho,V)\rightarrow (\rho^{\vee}, V^{\vee})$ be an isomorphism. The map $t$ can be used to define a bilinear form on $V$ as follows:
\begin{displaymath}
(w_{1}, w_{2})= \langle w_{1}, t(w_{2})\rangle, \quad \forall w_{1}, w_{2}\in V.
\end{displaymath}
$(\,,\,)$ is a non-degenerate form on $V$ and it satisfies the following invariance property
\begin{equation}\label{G-inv}
(\rho(g)w_{1}, \rho(g)w_{2})= (w_{1}, w_{2}), \quad \forall w_{1}, w_{2}\in V \text{ and } g \in G.
\end{equation}
Let $(\, , \,)_{\ast}$ be an other bilinear form on $V$ defined by
\begin{equation*}
(w_{1} , w_{2})_{\ast} = (w_{2}, w_{1}).\\
\end{equation*}
Clearly, this form is again non-degenerate and $G$-invariant in the sense of \eqref{G-inv}. Applying Schur's Lemma, it follows that
\begin{equation*}\label{dual}
(w_{1} , w_{2})_{\ast} = c(w_{1}, w_{2})
\end{equation*}
for some non-zero scalar $c$. A simple computation shows that $c\in \{\pm 1\}$. Indeed,
\begin{displaymath}
(w_{1},w_{2}) = (w_{2},w_{1})_{\ast} = c(w_{2},w_{1}) = c(w_{1},w_{2})_{\ast} = c^{2}(w_{1},w_{2}).
\end{displaymath}
We set $c=\varepsilon{(\rho)}$ and call it the (ordinary) sign of $\rho$. It clearly depends only on the equivalence class of $\rho$. To summarize, the form $(\,,\,)$ is symmetric or skew-symmetric and the sign $\varepsilon(\rho)$ determines its type. We call the representation $\rho$ to be \textit{orthogonal} or \textit{symplectic} depending on whether $\varepsilon(\rho)=1$ or $\varepsilon(\rho)=-1$.

\subsection{Rodier's theorem on compact approximation of Whittaker models}\label{Rodier's theorem on compact approximation of Whittaker models} Let $G=G(F)$ be a split connected reductive algebraic group over $F$. Let $\pi$ be an irreducible smooth representation of $G$ and $\psi_{0}$ be a non-trivial additive character of $F$ with $\Ker(\psi_{0})=\mathfrak{o}$. Let $B=TU$ be a Borel subgroup in $G$ and $\psi$ be a non-degenerate character of $U$. In \cite{Rod}, Section III,  Rodier constructs a sequence $(H_{m}, \psi_{m})$ of compact open subgroups $H_{m}$ and characters $\psi_{m}$ of $H_{m}$ which approximates the pair $(U,\psi)$ and establishes the following:
\[\dim_{\mathbb{C}}\Hom_{U}(\pi,\psi)= \lim_{m\rightarrow \infty} \dim_{\mathbb{C}} \Hom_{H_{m}}(\pi, \psi_{m}) .\]
For the sake of clarity, we recall the statement of Rodier's theorem below. 

\begin{theorem}[Rodier]\label{Rodiers theorem} Let $\pi$ be an irreducible smooth representation of $G$ and $\psi$ be a non-degenerate character
of $U$. Then there exists a compact open subgroup $K$ of $G$ and a character $\psi_{K}$ of $K$ satisfying 
\[\psi_{K}|_{K\cap U}=\psi|_{K\cap U}\]
such that 
\[\dim_{\mathbb{C}} \Hom_{K}(\pi, \psi_{K}) = \dim_{\mathbb{C}}\Hom_{U}(\pi,\psi).\]
\end{theorem}

\subsubsection{Compact approximation for $(U, \psi)$}\label{Compact-approximation-for-SL(2,F)} 
Let $G=\GL(2,F)$ and $U$ be the subgroup of upper triangular unipotent matrices in $G$. Let $\psi$ be the character of $U$ given by 
\begin{equation}\label{character-of-Unipotent-in-G}
    \psi\left(\begin{bmatrix} 1 & x \\ 0 & 1\end{bmatrix}\right) =\psi_{0}(x).
\end{equation} 
For $m \geq 1,$ let $$G_m = \left\{\begin{bmatrix}
    x & y  \\
    z & w
\end{bmatrix} \in \GL(2,\mathfrak{o})  : x, w \in 1+ \mathfrak{p}^{m}, y, z \in \mathfrak{p}^{m} \right\}.$$ Let $U_m = U \cap G_m,$ $T_m = T \cap G_m$ and $U_m^{-} = U^{-} \cap G_m$, where $U^{-}$ and $T$ are the subgroups of lower triangular unipotent matrices and diagonal matrices in $G$. We have the following Iwahori factorization of $G_{m}$ given by $$G_m = U_m^{-} T_m U_m.$$  Let $\chi_m$ be the character of $G_m$ defined by $$\chi_m(g)= \chi_{m}(u^{-} t u) = \psi_{0}(\varpi^{-2m} u_{12}),$$ where $u = \begin{bmatrix}
    1 & u_{12}  \\
    0 & 1
\end{bmatrix} \in U_m$. Let $d = \begin{bmatrix}
    1 & 0  \\
    0 & \varpi^2
\end{bmatrix}$ and let $H_m = d^{m} G_m d^{-m}$. Thus, we have $$H_m = \left\{ \begin{bmatrix}
    x & y  \\
    z & w
\end{bmatrix} \in G : x, w \in 1+ \mathfrak{p}^{m}, y \in \mathfrak{p}^{-m}, z \in \mathfrak{p}^{3m} \right\}.$$
Let $\psi_m$ be the character of $H_m$ defined by $$\psi_m(h) = \chi_m(d^{-m} h d^{m}).$$ 
Then  $\{(H_m, \psi_m): m \geq 1 \}$ is a compact approximation for $(U, \psi)$. Using Rodier's theorem we have that for any  irreducible smooth representation $\pi$  of $G$, 
\[\dim_{\mathbb{C}} \Hom_{H_m}(\pi, \psi_{m}) = \dim_{\mathbb{C}}\Hom_{U}(\pi,\psi),\] for all large enough $m.$

\begin{remark}\label{compact approx inside SL(2)} It is important to note that Rodier's theorem holds even if we replace the subgroups $G_{m}$  with $G_{m}\cap \SL(2,F)$. Henceforth, we will assume that for each $m\geq 1$, $G_{m}$ is a subgroup of $\SL(2,F)$. 
\end{remark}

\subsection{Prasad's trick for computing the sign} 

 Let $G=G(F)$ be the group of $F$-points of a quasi-split reductive group over $F$. Let $B=TU$ be a Borel subgroup in $G$. In this section, we recall a result of Prasad (see Proposition 2 in \cite{Pra[2]}).   

\begin{proposition}[Prasad]\label{Prasad's lemma} Let $s$ be an element of $G$ which normalizes $U$ and whose square belongs to the center of $G$. Let $\psi: U\rightarrow \mathbb{C}^{\times}$ be a non-degenerate character of $U$ which is taken to its inverse by the inner conjugation action of $s$ on $U$. Suppose that $\rho$ is a generic irreducible representation of $G$. Then if $\rho$ is self-dual, it is orthogonal if and only if the element $s^{2}$ belonging to the center of $G$ operates by $1$ on $\rho$.
\end{proposition}

The key idea of Prasad is to work with a compact approximation $(H_{m}, \psi_{m})$ for $(U,\psi)$ given by Rodier and use the fact that $\rho|_{H_{m}}$ is semi-simple and contains the character $\psi_{m}$ with multiplicity one to prove the above proposition. \\

Let $G=\GL(2,F)$ and  $(H_{m}, \psi_{m})$ be the compact approximation of $(U, \psi)$ obtained in \S~\ref{Compact-approximation-for-SL(2,F)}. We can show that there exists an element $s\in G$ such that it satisfies the conditions of Prasad's lemma for both the pairs $(H_{m}, \psi_{m})$ and $(U, \psi)$. 

\begin{lemma}\label{Prasad's-lemma-GL(2)} Let $s=\begin{bmatrix} 1 & 0 \\ 0 & -1\end{bmatrix}\in T$. Then we have
\begin{enumerate}
\item[\emph{1)}] $s^{2}\in Z(G)$. \\

\item[\emph{2)}] $\psi(sus^{-1})=\psi^{-1}(u), \forall u \in U$. \\

\item[\emph{3)}] $sH_{m}s^{-1}=H_{m}$.\\

\item[\emph{4)}] $\psi_{m}(shs^{-1})=\psi_{m}^{-1}(h), \forall h \in H_{m}.$

\end{enumerate}
\end{lemma}

\subsection{A multiplicity one result of Szpruch for $\widetilde{\SL}(2, F)$}\label{result-of-Szpruch} Let $H= \SL(2,F)$ and $U$ be the subgroup of upper triangular unipotent matrices in $H$. 
Let $\psi$ be a non-trivial character of $F$. Let $\widetilde{U} = p^{-1}(U)$ where $p:\widetilde{H}\rightarrow H$ is the projection of $\widetilde{H}$ onto $H$. Since $c(U, U) =1,$ $\widetilde{H}$ splits over $U$ with respect to the natural section $\ell$. Thus, we have
$\widetilde{U} \cong U \times \mu_{2}$. Let $\tilde{\psi}$ be the character of $\widetilde{U}$ defined by 
\begin{equation*}\label{psi tilde definition}
\tilde{\psi}(u ,\epsilon)=\epsilon \psi(u). 
\end{equation*}
We have the following result due to Szpruch (see Theorem 3.4 in \cite{Szpruch}).

\begin{theorem}[Szpruch]\label{Szpruch} Let  $\pi$ be an irreducible smooth  admissible representation of $\widetilde{H}$. Then $$\dim_{\mathbb{C}} \Hom_{\widetilde{U}}(\pi, \tilde{\psi}) \leq 1.$$
\end{theorem}

An irreducible smooth representation $\pi$ of 
$\widetilde{H}$ is said to be $\tilde{\psi}$-generic if 
$\Hom_{\widetilde{U}}(\pi, \tilde{\psi}) \neq 0$. 

\begin{remark}\label{dimension is 1} If $\pi$ is $\tilde{\psi}$-generic, it follows that $$\dim_{\mathbb{C}} \Hom_{\widetilde{U}}(\pi, \tilde{\psi}) = 1.$$
\end{remark}

\section{Compact approximation for $(\widetilde{U}, \tilde{\psi})$}\label{Adapting Rodier's compact approximation to cover}

Let $G=\GL(2,F)$ and $\{(H_{m}, \psi_{m}): m\geq 1\}$ be a compact approximation of $(U, \psi)$ with $H_{m}$ a subgroup of $H=\SL(2,F)$ (see Remark~\ref{compact approx inside SL(2)}). Let $\widetilde{U}=p^{-1}(U)$ and $\tilde{\psi}$ be the character of $\widetilde{U}$ defined by $(u, \epsilon) \mapsto \epsilon \psi_0(u).$ In this section, we construct a compact approximation for the pair $(\widetilde{U}, \tilde{\psi})$. We continue with the notations of \S~\ref{Compact-approximation-for-SL(2,F)}. Before we proceed further, we record some preliminary results that we need.

\begin{lemma}\label{elemnts-of-1+p-square} Suppose that characteristic of $k_{F}$ is odd and $x\in 1+\mathfrak{p}$. There exists $y\in \mathfrak{o}^{\times}$ such that $x=y^{2}$. In other words, every element in $1+\mathfrak{p}$ is a square in $\mathfrak{o}^{\times}$. 
\end{lemma}
\begin{proof} The result follows from a simple application of Hensel's lemma. 
\end{proof}

\begin{lemma}\label{G-tilde-splits-over-G_m-and-H_m}
For $m\geq 1$, we have 
\begin{enumerate}
\item[\emph{1)}] $c|_{G_{m}\times G_{m}}=1.$ 
\vspace{0.2 cm}

\item[\emph{2)}] $c|_{H_{m}\times H_{m}}=1.$
\end{enumerate}
That is, $\widetilde{G}$ splits over $G_{m}$ and $H_m$ with respect to the natural section $\ell$.
\end{lemma}

\begin{proof} We prove only 1). The computations needed for the proof of 2) are similar. Let $g_{1}, g_{2} \in G_{m}$. Suppose that $g_{1}=
\begin{bmatrix}
a_{1} & b_{1} \\
c_{1} & d_{1}
\end{bmatrix}$ and $g_{2}=
\begin{bmatrix}
a_{2} & b_{2} \\
c_{2} & d_{2}
\end{bmatrix}$. We consider the following cases:
\begin{enumerate}
\item[a)] $c_{1}=0, c_{2}=0$.
\item[b)] $c_{1}\neq 0, c_{2}=0$. 
\item[c)] $c_{1}=0, c_{2}\neq 0$. 
\item[d)] $c_{1}\neq 0, c_{2}\neq 0$.
\end{enumerate}
and in each case we show that $c(g_{1},g_{2})=1$. We have \[  g_{1}g_{2}=
\begin{bmatrix}
a_{1}a_{2}+b_{1}c_{2} & a_{1}b_{2}+b_{1}d_{2}\\
 a_{2}c_{1}+c_{2}d_{1} & c_{1}b_{2}+d_{1}d_{2}
\end{bmatrix}.
\]
For a) if $c_{1}=c_{2}=0$, we have
\[
 c(g_{1},g_{2}) =\left\langle\frac{d_{1}d_{2}}{d_1}, \frac{d_{1}d_{2}}{d_{2}}\right\rangle\ = \left\langle d_2, d_1 \right\rangle =1.
\]
For b) if $c_{1} \neq 0$, and  $c_{2}=0$, we have
\[
c(g_1,g_2)=\left\langle\frac{a_2c_1}{c_1}, \frac{a_2c_1}{d_2}\right\rangle\ = \left\langle a_2,\frac{a_2c_1}{d_2} \right\rangle =1. 
\]
For c) if $c_{1}=0$, and $c_{2}\neq 0$, we have
\[
c(g_{1},g_{2})=\left\langle\frac{c_{2}d_{1}}{d_{1}}, \frac{c_{2}d_{1}}{c_{2}}\right\rangle\ = \left\langle c_{2},d_{1}\right\rangle =1.
\]
For d) suppose that $c_{1} \neq 0$, and $c_{2}\neq 0$. Assume that $a_{2}c_{1}+c_{2}d_{1}\neq 0$. Let $\alpha = {a_{2}}^{-1}{c_{1}}^{-1}c_{2}d_{1}$. We have 
\begin{align*}
c(g_1,g_2)&= \left\langle \frac{a_2c_1+c_2d_1}{c_1}, \frac{a_2c_1+c_2d_1}{c_2}\right\rangle \\
&= \left\langle a_2(1+\alpha), d_1(1+\alpha^{-1}) \right\rangle \\
&=  \left\langle 1+\alpha , 1+\alpha^{-1}   \right\rangle \\
&=  \left\langle 1+\alpha, -(1+\alpha)(-\alpha^{-1})   \right\rangle \\
&=  \left\langle 1+\alpha, -(1 + \alpha)   \right\rangle   \left\langle 1+\alpha,   -\alpha^{-1}  \right\rangle    \\
&=  \left\langle \alpha, 1 \right\rangle ^{-1}\\
&= 1.
\end{align*}
On the other hand, if $a_{2}c_{1}+c_{2}d_{1}=0$, we have
\begin{align*}
c(g_{1},g_{2})&= \left\langle \frac{c_{1}b_{2}+d_{1}d_{2}}{c_{1}}, \frac{c_{1}b_{2}+d_{1}d_{2}}{c_{2}}\right\rangle \\
&= \left\langle b_{2}+{c_{1}}^{-1}d_{1}d_{2}, (b_{2}+{c_{1}}^{-1}d_{1}d_{2}){c_{2}}^{-1}c_{1}\right\rangle \\
&= \left\langle b_{2}+{c_{1}}^{-1}d_{1}d_{2}, -(b_{2}+{c_{1}}^{-1}d_{1}d_{2})\right\rangle \left\langle b_{2}+{c_{1}}^{-1}d_{1}d_{2}, -{c_{2}}^{-1}c_{1} \right\rangle \\
&= \left\langle b_{2}+{c_{1}}^{-1}d_{1}d_{2}, -{c_{2}}^{-1}c_{1} \right\rangle \\
&= \left\langle b_{2}+{c_{1}}^{-1}d_{1}d_{2}, \frac{d_{1}}{a_{2}}\right\rangle \\
&= 1. 
\end{align*} 
\end{proof}

\begin{remark} In the above cocycle computations, we have used $a_{2}, d_{1}, d_{2} \in 1+\mathfrak{p^{m}}\subset 1+\mathfrak{p}$ for $m\geq 1$ and Lemma~\ref{elemnts-of-1+p-square} to simplify the calculations. We have also used property 6) of Proposition~\ref{properties of the Hilbert symbol} in d) above. 
\end{remark}
For $m\geq 1$, let $\widetilde{G}_{m}, \widetilde{H}_{m}, \widetilde{U}^{-}_{m}, \widetilde{T}_{m}$ and $ \widetilde{U}_{m}$ denote the inverse image under the projection $p: \widetilde{G}\rightarrow G$ of $G_{m}, H_{m}, U^{-}_{m}, T_{m}$ and $U_{m}$ respectively. We have the following lemma which enables us to adapt the compact approximation construction of Rodier to $\widetilde{\GL}(2, F)$ as well as $\widetilde{\SL}(2, F)$.

\begin{lemma}\label{basic lemma to get compact approx for SL(2)-tilde} Let $\psi_{0}$ be a non-trivial character of $F$ with $\Ker(\psi_{0})=\mathfrak{o}$. For $m \geq 1,$ we have\\

\begin{enumerate}
    \item[\emph{1)}] $\widetilde{G}_{m} = \widetilde{U}_{m}^{-} \widetilde{T}_{m} \widetilde{U}_{m}$.\\
    
    \item[\emph{2)}] For $(x,\epsilon)\in \widetilde{G}_{m},$ define $\tilde{\chi}_{m} : \widetilde{G}_{m} \to \mathbb{C}^{\times}$ as 
    \[\tilde{\chi}_{m}(x,\epsilon)= \epsilon \psi_{0}(\varpi^{-2m} p(u,1)), \]
    where $(x,\epsilon)= (u^{-}, 1)(t,\epsilon)(u,1)$.
    Then, $\tilde{\chi}_{m}$ is a character of $\widetilde{G}_{m}$.\\
    
    \item[\emph{3)}] $\widetilde{H}_{m} = (d^{m},1) \widetilde{G}_{m} (d^{m},1)^{-1}$. \\
    
    \item[\emph{4)}] Define $\tilde{\psi}_{m} : \widetilde{H}_{m} \to \mathbb{C}^{\times}$ as 
    \[\tilde{\psi}_{m}(x, \epsilon)= \tilde{\chi}_{m} ((d^m,1)^{-1} (x,\epsilon) (d^m,1)).\]
    Then, $\tilde{\psi}_{m}$ is a character of $\widetilde{H}_{m}$. 
   
\end{enumerate}
\end{lemma}

\begin{proof}  \hfill\\ 
\begin{enumerate}

 \item[1)] Since $ U^{-}_{m}, T_{m}$ and $U_{m}$ are subgroups of $G_{m}$ and  $p: \widetilde{G}\rightarrow G$ is a homomorphism, we have that  $ \widetilde{U}_{m}^{-} \widetilde{T}_{m} \widetilde{U}_{m} \subseteq \widetilde{G}_{m}$.
           For $(x, \epsilon) \in \widetilde{G}_{m},$ we have $p(x, \epsilon)=x \in G_m$. Using the Iwahori Factorization of $G_m,$ we have  $x=u^- tu$.
           By part 1) of Lemma \ref{G-tilde-splits-over-G_m-and-H_m}, we get $c(u^-t, u) = 1 = c(u^-, t).$           
           Thus we have  $(x, \epsilon) = (u^-, 1)(t,\epsilon)(u,1).$ \\

\item[2)]
We clearly have $(x,\epsilon) = (u^-t u, \epsilon)$. Therefore,
\begin{align*}
\tilde{\chi}_{m}(x,\epsilon) &= \epsilon \psi_0(\varpi^{-2m} p(u,1))\\
&= \epsilon \psi_0(\varpi^{-2m} u) \\
&= \epsilon \chi_{m}(x).
\end{align*}
Applying Lemma \ref{G-tilde-splits-over-G_m-and-H_m} we have $c(g,h)=1, \forall g,h \in G_{m}$. Thus, 
\begin{align*}
\tilde{\chi}_{m}((x, \epsilon)(y, \beta)) &= \tilde{\chi}_{m}(xy, c(x,y)\epsilon \beta)\\
&= \epsilon\beta\chi_{m}(xy)\\
&= \epsilon\chi_{m}(x)\beta\chi_{m}(y)\\
&= \tilde{\chi}_{m}(x, \epsilon)\tilde{\chi}_{m}(y, \beta).
\end{align*}

\item[3)] Recall that $H_m = d^m G_m d^{-m}.$ Since $\widetilde{H}_m \cong H_m \times \mu_2,$ we have that $ (d^m,1) \widetilde{G}_{m} (d^m,1)^{-1} \subseteq \widetilde{H}_{m}.$ 
Conversely, let $(y, \beta) \in \widetilde{H}_{m}.$ Take $(z, \gamma) \in \widetilde{G}_m,$ where  $z = d^{-m} y d^m$ and $ \gamma = \beta \alpha^{-1}$ with $\alpha = c(d^m z,d^{-m}) c(d^m,z) c(d^m,d^{-m})^{-1}.$ It is direct to see that $(d^m,1) (z, \gamma)(d^m,1)^{-1} = (y, \beta).$ \\

\item[4)] We have 
\begin{align*}
\tilde{\psi}_{m}((h_{1},\epsilon_{1})(h_{2},\epsilon_{2})) &= \tilde{\chi}_{m}({(d^{m},1)}^{-1}(h_{1},\epsilon_{1})(h_{2},\epsilon_{2})(d^{m},1))\\
&=\tilde{\chi}_{m}({(d^{m},1)}^{-1}(h_{1},\epsilon_{1})(d^{m},1){(d^{m},1)}^{-1}(h_{2},\epsilon_{2})(d^{m},1))\\
&=\tilde{\chi}_{m}({(d^{m},1)}^{-1}(h_{1},\epsilon_{1})(d^{m},1))\tilde{\chi}_{m}({(d^{m},1)}^{-1}(h_{2},\epsilon_{2})(d^{m},1))\\
&=\tilde{\psi}_{m}(h_{1},\epsilon_{1})\tilde{\psi}_{m}(h_{2},\epsilon_{2}).
\end{align*}
\end{enumerate}    
\end{proof}

\begin{lemma}\label{lemma needed to show characters of H_m agree}
Let $\tilde{\psi}_{m}$ be the character of $ \widetilde{H}_{m}$ defined in Lemma \ref{basic lemma to get compact approx for SL(2)-tilde}. Then, we have 
$$\tilde{\psi}_{m} (x,\epsilon)=\epsilon \psi_{m}(x).$$
\end{lemma}

\begin{proof}
 Since $d^{-m}x d^{m} \in G_m,$ we can write $d^{-m}x d^{m}= u^{-}t u.$ Let $\eta =  c(d^{-m}x, d^m) c(d^{-m}, x) c(d^m, d^{-m})^{-1}$. Suppose that $x = \begin{bmatrix}
     \alpha & \beta \\
     \gamma & \delta
 \end{bmatrix}.$ Then, we have $c(d^m, d^{-m}) = \langle \varpi^{-m} \, , \varpi^m  \, \rangle,$ 
 \begin{equation*}
	c(d^{-m}x, d^m) = \begin{cases}
		\langle \varpi^{m} \, , \gamma \varpi^{-m}  \, \rangle, & \gamma \neq 0 \\
		\langle \varpi^{m} \, , \delta \varpi^{-m}  \, \rangle, & \gamma = 0
	\end{cases} \quad \text{and} \quad c(d^{-m}, x) = \begin{cases}
		\langle \gamma \, ,\varpi^{-m}  \, \rangle, & \gamma \neq 0 \\
		 \langle \delta \, ,\varpi^{-m}  \, \rangle, & \gamma = 0.
	\end{cases}
\end{equation*}
An easy computation gives $\eta =1$, and it follows that 
 $$(d^{m},1)^{-1}(x,\epsilon)(d^{m},1)  =  (u^{-},1)(t, \epsilon)(u,1).$$  
Thus we have, 
\begin{align*}
\tilde{\psi}_m(x,\epsilon)&=\tilde{\chi}_m({(d^{m},1)}^{-1}(x,\epsilon)(d^{m},1)) \\
&=\tilde{\chi}_m((u^{-},1)(t, \epsilon)(u,1))\\
&=\epsilon\psi_0({\varpi}^{-2m} p(u,1))\\
&=\epsilon\psi_0({\varpi}^{-2m} u)\\
&=\epsilon\chi_m(d^{-m}x d^{m}) \\
&=\epsilon\psi_m(x).
\end{align*}
\end{proof}
From Lemma \ref{G-tilde-splits-over-G_m-and-H_m}, we have $\widetilde{H}_{m} \cong H_{m}\times \mu_{2}$. Let $\tilde{\psi}_{m}$ be the character of $\widetilde{H}_{m}$ defined by 
\begin{equation}\label{character of H_m tilde via lifting}
    \tilde{\psi}_{m}(x, \epsilon) = \epsilon \psi_{m}(x).
\end{equation}
By Lemma \ref{lemma needed to show characters of H_m agree}, it is clear that the character 
$\tilde{\psi}_{m}$ of $\widetilde{H}_{m}$ defined in Lemma \ref{basic lemma to get compact approx for SL(2)-tilde} and \eqref{character of H_m tilde via lifting} agree. It is clear that $\widetilde{H}_{m}$ is open in $\widetilde{G}$.  Since $p: \widetilde{G} \rightarrow G$ is a proper map, it follows that $\widetilde{H}_{m}$ is compact in $\widetilde{G}$. Let $B^{-}$ be the subgroup of lower triangular matrices in $G$ and write $\widetilde{B}^- = p^{-1}(B^{-})$. It can be shown that the collection  $\{ (\widetilde{H}_{m}, \tilde{\psi}_{m}): m \geq 1 \}$ satisfies the conditions analogous to Lemma 2 in \cite{Rod}, which we include in the following lemma.

\begin{lemma} We have \\

\begin{enumerate}
\item[\emph{1)}] $\widetilde{H}_{m} \cap \widetilde{U}$ is increasing and $\widetilde{H}_{m} \cap \widetilde{B}^-$ is decreasing sequence of compact open subgroups of $\widetilde{U}$ and $ \widetilde{B}^-$ respectively. \\

\item[\emph{2)}] $\displaystyle \bigcup_{m \geq 1}(\widetilde{H}_{m} \cap \widetilde{U}) = \widetilde{U}$ and $\displaystyle \bigcap_{m \geq 1}(\widetilde{H}_{m} \cap \widetilde{B}^-) = \{(I_2, \pm 1) \}$. \\
\vspace{0.3 cm}

\item[\emph{3)}] $\tilde{\psi}_{m} \big |_{\widetilde{H}_{m} \cap \widetilde{U}} = \tilde{\psi} \big |_{\widetilde{H}_{m} \cap \widetilde{U}}$. 
\end{enumerate}
\end{lemma}

\begin{proof} \hfill \\
\begin{enumerate}
\item[1)] Since $p:\widetilde{G}\rightarrow G$ is a continuous and surjective homomorphism 1) follows. \\
        
\item[2)] Clearly $\displaystyle \bigcup_{m \geq 1} (\widetilde{H}_m \cap \widetilde{U}) \subseteq \widetilde{U}$. For $(u, \epsilon) \in \widetilde{U}$, using $\{(H_m, \psi_m): m \geq 1\}$ is a compact approximation for the pair $(U, \psi)$, we have $u\in (H_{m} \cap U)$ for some $m$. Thus, 
\[(u, \epsilon)\in p^{-1}(u) \subseteq p^{-1}(H_m \cap U) \subseteq p^{-1}(H_m)\cap p^{-1}(U)= \widetilde{H}_m \cap \widetilde{U}.\]

To prove the second part,  we note that ${H}_{m} \cap B^-$ splits in $\widetilde{G}$  for $m \geq 1$ (see Lemma~\ref{G-tilde-splits-over-G_m-and-H_m}). Since $\widetilde{H}_{m} \cap \widetilde{B}^- = \widetilde{ {H}_{m} \cap B^-},$ result follows.\\

\item[3)] Let $(x,\epsilon) \in \widetilde{H}_m \cap \widetilde{U}$. Then  $p(x, \epsilon)=x \in H_m \cap U$ and we have 
\[
\tilde{\psi}_{m}(x, \epsilon) = \epsilon \psi_{m}(x)= \epsilon \psi(x) = \tilde{\psi} (x, \epsilon).
\]

\end{enumerate}
\end{proof}

\noindent Applying Rodier's theorem, we have for any irreducible smooth genuine representation $\varrho$ of $\widetilde{\SL}(2,F)$ 
\begin{equation}\label{Roder theorem for double cover of SL(2)}
    \dim_{\mathbb{C}} \Hom_{\widetilde{H}_{m}}(\varrho, \tilde{\psi}_{m}) = \dim_{\mathbb{C}} \Hom_{\widetilde{U}}(\varrho, \tilde{\psi}),
\end{equation}
for all large enough $m$.

\section{Main Theorem}\label{main-theorem}

In this section, we prove the main result. For the sake of clarity, we recall its statement below. 

\begin{theorem} Let $(\rho, V)$ be an irreducible smooth admissible genuine self-dual representation of $\widetilde{G}$. Suppose also that $\rho$ is distinguished and $-1\in (F^{\times})^{2}$. Then $\rho$ is orthogonal.     
\end{theorem}

Throughout,  we let $G=\GL(2, F)$ and $\widetilde{G} = \widetilde{\GL}(2,F)$. Let $(\rho, V)$ be an irreducible smooth admissible genuine and distinguished representation of $\widetilde{G}$. Let $\mu$ be a character of $\widetilde{Z}$ which extends the central character $\omega_{\rho}$. Let $\psi_{0}$ be a fixed non-trivial additive character of $F$ with $\Ker(\psi_{0})=\mathfrak{o}$. Let $\tilde{\psi}$ be the character of $\widetilde{U}$ given by $$\tilde{\psi}(\tilde{u})=\tilde{\psi}(u, \epsilon) = \epsilon \psi_{0}(u), $$ and let $\tilde{\psi}^{*}$ be the character of $\widetilde{Z}\widetilde{U}$ given by 
\[\tilde{\psi}^{*}(\tilde{z}\tilde{u})=\mu(\tilde{z})\tilde{\psi}(\tilde{u}).\]
Since $\rho$ is a distinguished representation, the character $\mu$ of $\widetilde{Z}$ is uniquely determined. By Theorem \ref{Multiplicity-result-Gelbart-Howe-Shapiro}, we have 
\begin{equation}\label{Multiplicity-result-Gelbart-Howe-Shapiro-with-psi-0}
    \dim_{\mathbb{C}}\Hom_{\widetilde{Z} \widetilde{U}}( \rho, \tilde{\psi}^{*}) = 1.
\end{equation}

\subsection{Properties of the character $\mu$} In this section, we derive some important properties of the character $\mu$ which is crucial in proving the main result of this paper. To be precise, we show that $\mu$ is a self-dual character (i.e., $\mu^{2}=1$) of $\widetilde{Z}$ using the fact that $\rho$ is a distinguished representation of $\widetilde{G}$ and $\mu=\nu^{a}$ for some $a\in F^{\times}/(F^{\times})^{2}$. Before we proceed further, we prove some preliminary lemmas.

\begin{lemma}\label{Hom-non-zer-with-mu-psi-inv}
$\Hom_{\widetilde{Z}\widetilde{U}}(\rho, \mu \tilde{\psi}^{-1}) \neq 0$.
\end{lemma}

\begin{proof}

Let $\tilde{s}=(s, \epsilon) \in \widetilde{G}$, where $s = \begin{bmatrix}
    1 & 0 \\
    0 & -1
\end{bmatrix}.$ For $\tilde{u} \in \widetilde{U}$, it is clear that $\tilde{s}\tilde{u} \tilde{s}^{-1}=\tilde{u}^{-1}.$
Since $-1\in (F^{\times})^{2}$, we get $\tilde{s}\tilde{z} \tilde{s}^{-1} = \tilde{z}$ for $\tilde{z} \in \widetilde{Z}$. 

Fix $0\neq f \in \Hom_{\widetilde{Z}\widetilde{U}}(\rho, \mu \tilde{\psi})$. Then
\begin{align*}
    f(\rho^{\tilde{s}}(\tilde{z}\tilde{u})v) &= f(\rho(\tilde{s}\tilde{z}\tilde{u}\tilde{s}^{-1})v)\\
    &= f(\rho(\tilde{z}\tilde{u}^{-1})v)  \\
    &=\mu(\tilde{z}) \tilde{\psi}^{-1}(\tilde{u})f(v).
\end{align*}
Using $\rho^{\tilde{s}} \simeq \rho$, the result follows.    
\end{proof}

\begin{lemma}\label{Hom-non-zer-with-mu-inv-psi}
    $\Hom_{\widetilde{Z}\widetilde{U}}(\rho, \mu^{-1} \tilde{\psi}) \neq 0.$
\end{lemma}

\begin{proof}
  By Lemma \ref{Hom-non-zer-with-mu-psi-inv}, we have $ \Hom_{\widetilde{Z}\widetilde{U}}(\rho, \mu \tilde{\psi}^{-1}) \neq 0$. For $0 \neq f \in \Hom_{\widetilde{Z}\widetilde{U}}(\rho, \mu \tilde{\psi}^{-1}),$ we have 
  \begin{equation}\label{equation-to-apply-sigma}
      f(\rho(\tilde{z}\tilde{u})v) = \mu(\tilde{z}) \tilde{\psi}^{-1}(\tilde{u}) f(v),
  \end{equation} 
  for $\tilde{u} \in \widetilde{U}, \tilde{z} \in \widetilde{Z}$ and $v \in V.$  Replacing $\tilde{z} \mapsto \tilde{z}^{-1}$  and $ \tilde{u} \mapsto \tilde{u}^{-1}$ in \eqref{equation-to-apply-sigma} and using that $\sigma$ is an anti-automorphism of $\widetilde{G}$ along with Lemma \ref{sigma fixes U tilde and Z tilde}, we get    
        $$ f \in \Hom_{\widetilde{Z}\widetilde{U}}(\rho^\sigma, \mu^{-1} \tilde{\psi}).$$  Applying Theorem \ref{dualizing involution sigma} and the fact that $\rho$ is self-dual, we get the result.
\end{proof}

\begin{lemma} $\mu^{-1}|_{\widetilde{Z^{2}}}=\omega_{\rho}$.
\end{lemma}

\begin{proof} Since $\rho\simeq \rho^{\vee}$, we have $\omega_{\rho}^{2}=1$. Thus for $x\in \widetilde{Z^{2}}$, we have
       \[\mu^{-1}(x)=\mu(x)^{-1}=\omega_{\rho}^{-1}(x) = \omega_\rho(x).\] 
\end{proof}

\begin{proposition}\label{mu-self-inverse} $\mu^{2}=1$.
\end{proposition}

\begin{proof} We have $\Hom_{\widetilde{Z}\widetilde{U}}(\rho, \mu^{-1} \tilde{\psi})\neq 0$ (Lemma~\ref{Hom-non-zer-with-mu-inv-psi}). Using Theorem \ref{Multiplicity-result-Gelbart-Howe-Shapiro}, we conclude that 
$$\dim_{\mathbb{C}}\Hom_{\widetilde{Z}\widetilde{U}}(\rho, \mu^{-1} \tilde{\psi})=1.$$ The result follows from \eqref{Multiplicity-result-Gelbart-Howe-Shapiro-with-psi-0} and the fact that $\rho$ is a distinguished representation of $\widetilde{G}$. 
\end{proof}

By \S~\ref{Shiv-Dipendra-results}, there exist an irreducible admissible genuine representation $\pi$ of $\widetilde{H}$ and a genuine character $\nu$ of $\widetilde{Z}$ that extends the central character $\omega_\pi$ of $\pi$ such that 
 $$\rho = {\Ind}_{\widetilde{Z}\widetilde{H}}^{\widetilde{G}}(\nu \pi).$$ 

\begin{lemma}\label{mu = nu^a} There exists $a \in F^{\times} / (F^{\times})^{2}$ such that  $\mu = \nu^{a}.$
\end{lemma}

\begin{proof} Applying \eqref{restriction-pi-tilde-Z-tilde-SL(2)-tilde} and using restriction is transitive, we get
$$\Hom_{\widetilde{Z}\widetilde{U}}(\rho, \tilde{\psi}^{*})= \bigoplus_{x \in F^\times / (F^{\times})^2} \Hom_{\widetilde{Z}\widetilde{U}}( (\nu \pi)^x,  \tilde{\psi}^{*} ).$$ 
By \eqref{Multiplicity-result-Gelbart-Howe-Shapiro-with-psi-0}, we have $\dim_{\mathbb{C}}\Hom_{\widetilde{Z}\widetilde{U}}(\rho, \tilde{\psi}^{*}) = 1.$ We can choose $ a \in F^{\times} / (F^{\times})^2$ such that
$$\Hom_{\widetilde{Z} \widetilde{U}}( (\nu  \pi)^a, \tilde{\psi}^{*}) \neq 0.$$ Thus we conclude that $\mu=\nu^a.$
\end{proof}

\subsection{Approximation for $(\widetilde{Z} \widetilde{U}, \tilde{\psi}^{*})$} We continue with the same notations as in \S~\ref{Adapting Rodier's compact approximation to cover}. For $m\geq 1$, let $(\widetilde{H}_{m}, \tilde{\psi}_{m})$ be a compact approximation for $(\widetilde{U}, \tilde{\psi})$ with $H_{m}$ a subgroup of $H$. We show that Rodier's theorem also holds in the context of $\widetilde{G}$ for the pair $(\widetilde{Z} \widetilde{U}, \tilde{\psi}^{*})$. Let $\tilde{\psi}_m^{*} :\widetilde{Z} \widetilde{H}_m \to \mathbb{C}^{\times}$ be the map defined by 
$$\tilde{\psi}_m^{*}(x h) = \mu(x) \tilde{\psi}_m(h)$$ for $x \in \widetilde{Z}$ and $ h \in \widetilde{H}_m.$ It is easy to verify that $\tilde{\psi}_m^{*}$ defines a character of $\widetilde{Z} \widetilde{H}_m $ as $\widetilde{Z}$ and $\widetilde{H}_m$ commute and $\tilde{\psi}_m$ agrees with $\mu$ on $\widetilde{Z} \cap \widetilde{H}_m.$ We have the following lemma.

\begin{lemma}\label{Hom-space-zero-for-x-neq-a} Let $\mu=\nu^{a}$, for some $a \in F^{\times} / (F^{\times})^{2}$. For $m \geq 1$, we have
$$\Hom_{\widetilde{Z}\widetilde{H}_{m}}((\nu \pi)^{x}, \tilde{\psi}_{m}^{*}) = 0,$$ for every $x \in F^{\times} / (F^{\times})^{2}$ with $x\neq a$. 
\end{lemma}

\begin{proof} Suppose that $0\neq f \in \Hom_{\widetilde{Z}\widetilde{H}_m}((\nu\pi)^x, \tilde{\psi}_m^{*})$. Then we have
$$ f((\nu\pi)^x(zh)v) = \nu^a (z) \tilde{\psi}_m(h) f(v)$$
for $ z \in \widetilde{Z},  h \in \widetilde{H}_m$ and $v \in V$. Choosing $v\in V$ such that $f(v)\neq 0$ and taking $h=1$, we have $\nu^{a} (z) = \nu^{x}(z)$ for every $z \in \widetilde{Z}$. It follows that $a^{-1}x \in (F^{\times})^2$ which is not possible. Hence the result. 
\end{proof}

\begin{theorem}\label{Rodier-theorem-for-Z-tilde-psi-tilde}
 Fix $ a \in F^{\times} / (F^{\times})^2$ such that  $\mu = \nu^a.$ For large $m$, we have 
\[
\dim_{\mathbb{C}} \Hom_{\widetilde{Z} \widetilde{H}_m} (\rho, \tilde{\psi}_m^{*}) 
= \dim_{\mathbb{C}} \Hom_{\widetilde{Z}\widetilde{U}} (\rho, \tilde{\psi}^*).
\]
\end{theorem}

\begin{proof} Using restriction is transitive and the description of $\rho$ together with \eqref{restriction-pi-tilde-Z-tilde-SL(2)-tilde}, we have
$$\Hom_{\widetilde{Z}\widetilde{H}_m}(\rho, \tilde{\psi}_{m}^{*} ) = \bigoplus_{x \in F^{\times} / (F^{\times})^{2}} \Hom_{\widetilde{Z}\widetilde{H}_m }((\nu \pi)^{x},  \tilde{\psi}_{m}^{*}).$$ 
Applying Lemma \ref{Hom-space-zero-for-x-neq-a}, we get  
\begin{align}\label{equation-1}
    \Hom_{\widetilde{Z}\widetilde{H}_{m}}(\rho, \tilde{\psi}_{m}^{*}) =  \Hom_{\widetilde{Z}\widetilde{H}_{m}}((\nu\pi)^{a},  \tilde{\psi}_{m}^{*}).
\end{align}
Clearly, the right-hand side space in \eqref{equation-1} is equal to $\Hom_{\widetilde{H}_{m}}(\pi^{a},  \tilde{\psi}_{m})$. Thus we have $$ \Hom_{\widetilde{Z} \widetilde{H}_{m}}(\rho, \tilde{\psi}_{m}^{*} )= \Hom_{ \widetilde{H}_{m}}(\pi^{a},  \tilde{\psi}_{m}).$$

In a similar way, we can prove that 
$$\Hom_{\widetilde{Z} \widetilde{U}}(\rho, \tilde{\psi}^{*})= \Hom_{\widetilde{U}}(\pi^{a}, \tilde{\psi}).$$
Using \eqref{Roder theorem for double cover of SL(2)} with 
$\varrho = \pi^{a}$ gives the result.
\end{proof}

\subsection{Proof of main theorem}

We will employ the idea of Prasad to compute the sign of the representation $\rho.$ To apply Prasad's trick in the current context, one needs the following:\\

\begin{enumerate}
    \item[a)] Existence of an element $\tilde{s} \in \widetilde{G}$ that takes the characters $\tilde{\psi}^{*}$ and $\tilde{\psi}_m^{*}$ of $\widetilde{Z} \widetilde{U}$ and $\widetilde{Z} \widetilde{H}_m$ respectively to their inverse under the inner conjugation action. \\

     \item[b)] Note that $\widetilde{Z} \widetilde{H}_m$ is not compact. Thus one has to prove that the restriction of $\rho$ to $\widetilde{Z}\widetilde{H}_{m}$ is semi-simple. \\
     
     \item[c)] For some $m \geq 1,$ the character $\tilde{\psi}_m^{*}$ should occur in $\rho|_{\widetilde{Z} \widetilde{H}_m}$ with multiplicity exactly one.
\end{enumerate}

\begin{lemma} Let $s=\begin{bmatrix}
    1 & 0 \\
    0 & -1
\end{bmatrix}$ and 
$\tilde{s}=(s,\varepsilon)\in \widetilde{G}$. We have 
\begin{enumerate}
\item[\emph{1)}] $\tilde{s}^{2}\in Z(\widetilde{G})$. \\

\item[\emph{2)}] $\tilde{\psi}^{*}(\tilde{s}\tilde{x}\tilde{s}^{-1})=\tilde{\psi}^{*}(\tilde{x}^{-1}), \quad \forall \tilde{x} \in \widetilde{Z} \widetilde{U}$.\\

\item[\emph{3)}] $\tilde{s}(\widetilde{Z} \widetilde{H}_{m})\tilde{s}^{-1} = \widetilde{Z} \widetilde{H}_{m}$. \\

\item[\emph{4)}] $\tilde{\psi}_{m}^{*}(\tilde{s}\tilde{y}\tilde{s}^{-1})= \tilde{\psi}_{m}^{*}(\tilde{y}^{-1}),  \quad \forall \tilde{y} \in \widetilde{Z} \widetilde{H}_{m}$.
\end{enumerate}
\end{lemma}

\begin{proof} \hfill \\
\begin{enumerate}[label=\arabic*)]
\item A simple computation gives $\tilde{s}^{2}= 1$. Thus $\tilde{s}^{2} \in Z( \widetilde{G}).$ \\
    
\item Let $\tilde{x} = \tilde{z} \tilde{u}\in \widetilde{Z} \widetilde{U}$. It is easy to see that $\tilde{s}\tilde{u} \tilde{s}^{-1} = \tilde{u}^{-1}$. Using $-1 \in (F^{\times})^{2}, $ we have $\tilde{s}\tilde{z} \tilde{s}^{-1}= \tilde{z}$. Thus
\begin{align*}
    \tilde{\psi}^*(\tilde{s} \tilde{x} \tilde{s}^{-1})
    &= \tilde{\psi}^* (\tilde{z} \tilde{u}^{-1})\\
    &= \mu (\tilde{z}) \tilde{\psi}(\tilde{u}^{-1}).
\end{align*}
Using Proposition \ref{mu-self-inverse} and the fact that $\widetilde{Z}$ commutes with $\widetilde{U}$, the result follows. \\

\item It is enough to show that $\tilde{s}$ normalizes $\widetilde{H}_m$. By Lemma \ref{Prasad's-lemma-GL(2)}, $sH_{m}s^{-1} = H_{m}$. Since $c(H_{m},H_{m})=1$ (Lemma \ref{G-tilde-splits-over-G_m-and-H_m}), $\widetilde{G}$ splits over $H_{m}$. Hence the result. \\

\item Take $\tilde{y}=\tilde{z} \tilde{h} \in \widetilde{Z}\widetilde{H}_m$, where $ \tilde{z} \in \widetilde{Z}$ and $\tilde{h} = (h, \epsilon) \in \widetilde{H}_m.$ By Lemma \ref{Prasad's-lemma-GL(2)}, we have $$\psi_m(s h s^{-1})=\psi_m^{-1}(h).$$ By part 2), we also have $\tilde{s}\tilde{z} \tilde{s}^{-1}= \tilde{z}$. Thus
\begin{align*}
\tilde{\psi}^{*}_{m} ( \tilde{s} \tilde{z}\tilde{h} \tilde{s}^{-1} ) 
&= \mu(\tilde{s} \tilde{z} \tilde{s}^{-1}) \, \tilde{\psi}_m(\tilde{s} \tilde{h}\tilde{s}^{-1}) \\
&= \mu(\tilde{z}) \, \tilde{\psi}_m^{-1}(\tilde{h}).
\end{align*}
The assertion follows from Proposition \ref{mu-self-inverse} and the fact that elements in $\widetilde{Z}$ and $\widetilde{H}_m$ commute.
\end{enumerate}
\end{proof}

\begin{proposition}\label{restriction-of-rho-semi-simple} For $m \geq 1$, $\rho|_{\widetilde{Z} \widetilde{H}_m}$ is semi-simple.
\end{proposition}

\begin{proof} From \eqref{restriction-pi-tilde-Z-tilde-SL(2)-tilde}, we have  
\[
\rho|_{\widetilde{Z} \widetilde{H}} = \bigoplus_{a \in F^{\times} / (F^{\times})^{2}} (\nu\pi)^{a}.
\]
Let $V_{a}$ denote the space for $(\nu\pi)^{a}$ where $a\in F^{\times} / (F^{\times})^{2}$. Since $\widetilde{H}_{m}$ is a subgroup of $\widetilde{H}$, $V_{a}$ is invariant under the action of $\widetilde{Z}\widetilde{H}_{m}$. Thus, if each $V_{a}$ were irreducible as a $\widetilde{Z}\widetilde{H}_{m}$-module, the result would follow immediately. If not, we may proceed as follows. Fix $a\in F^{\times} / (F^{\times})^{2}$. It is enough to show that $((\nu \pi)^{a}, V_{a})$ is semi-simple as a representation of $\widetilde{Z}\widetilde{H}_{m}$.  
Since $\widetilde{H}_m$ is a compact and open subgroup, it follows that the restriction of $(\nu\pi)^{a}$ to $\widetilde{H}_{m}$ is semi-simple. Thus, we get a decomposition 
\[
V_a = \bigoplus_{i \in I} V_{a,i}
\]
with each $V_{a,i}$ an irreducible $\widetilde{H}_{m}$-invariant subspace of  $V_{a}$. It is easy to see that $V_{a,i}$ is  $\widetilde{Z}\widetilde{H}_{m}$-invariant.  Indeed, 
\[
\rho (\tilde{z} \tilde{g}) w   = (\nu \pi)^a (\tilde{z} \tilde{g}) w 
= \nu^a(\tilde{z}) \pi^a(\tilde{g})w \in V_{a,i}
\]
for $\tilde{z} \in \widetilde{Z}, \tilde{g} \in \widetilde{H}_m$ and $w \in V_{a,i}.$ Clearly, $V_{a,i}$ has no non-zero $\widetilde{Z} \widetilde{H}_m$-invariant subspace other than $V_{a,i}$ itself. Hence the result.  
\end{proof}

\begin{remark} If we take $H_{m}$ to be a subgroup of $\GL(2,F)$, it seems difficult to show that $\rho|_{\widetilde{Z}\widetilde{H}_{m}}$ is semi-simple. To fix this complication, we take $H_{m}$ to be a subgroup of $\SL(2,F)$. 
\end{remark}

Choose $m$ large enough and denote the pair $(\widetilde{Z} \widetilde{H}_{m}, \tilde{\psi}_{m}^{*})=( \widetilde{K}, \tilde{\psi}_{\widetilde{K}}^{*}).$ Since $\rho$ is an irreducible admissible and distinguished representation of $\widetilde{G}$, by \eqref{Multiplicity-result-Gelbart-Howe-Shapiro-with-psi-0} and Theorem \ref{Rodier-theorem-for-Z-tilde-psi-tilde}, we have
$$ \dim_{\mathbb{C}} \Hom_{\widetilde{K}}(\rho, \tilde{\psi}_{\widetilde{K}}^{*}) = \dim_{\mathbb{C}} \Hom_{\widetilde{Z}\widetilde{U}}(\rho, \tilde{\psi}^{*})=1.$$
By Proposition \ref{restriction-of-rho-semi-simple}, the restriction of $\rho$ to $\widetilde{K}$ is semi-simple. Thus we see that the character $\tilde{\psi}_{\widetilde{K}}^{*}$ occurs with multiplicity one in the restriction of $\rho$ to $\widetilde{K}$.  \\
 
Let  $(~, ~ )$ be the non-degenerate $\widetilde{G}$-invariant bilinear form on $V$. Let $0 \neq v_{0} \in \tilde{\psi}^{*}_{\widetilde{K}}$. To determine the sign $\varepsilon{(\rho)}$, it is enough to show that  
\[(\rho(\tilde{s})v_{0}, v_{0})\neq 0.\]
Since $\tilde{\psi}^{*}_{\widetilde{K}}$ occurs with multiplicity one in $\rho|_{\widetilde{K}}$ and $\rho$ is ${\widetilde{K}}$-semi-simple, there exists $0 \neq v_{0}\in V$ such that $\rho(h)v_{0}=\tilde{\psi}^{*}_{\widetilde{K}}(h)v_{0}$ for all $h\in \widetilde{K}$. Using the fact that $\tilde{s}$ normalizes $\widetilde{K}$ and $\tilde{\psi}^{*}_{\widetilde{K}}(\tilde{s}^{-1}h\tilde{s})=(\tilde{\psi}^{*}_{\widetilde{K}})^{-1}(h)$, we have $$\rho(h\tilde{s})v_{0}=(\tilde{\psi}^{*}_{\widetilde{K}})^{-1}(h)\rho(\tilde{s})v_{0}, \forall h\in \widetilde{K}.$$ We consider the cases when $\tilde{\psi}^{*}_{\widetilde{K}}\neq (\tilde{\psi}^{*}_{\widetilde{K}})^{-1}$ and $\tilde{\psi}^{*}_{\widetilde{K}}=(\tilde{\psi}^{*}_{\widetilde{K}})^{-1}$.\\

\begin{enumerate} 
\item[a)] Suppose that $\tilde{\psi}^{*}_{\widetilde{K}}\neq (\tilde{\psi}^{*}_{\widetilde{K}})^{-1}$. Since $(~, ~)$ is $\widetilde{G}$-invariant, we have $$(v_0, v_0) = (\tilde{\psi}^{*}_{\widetilde{K}})^2(h) (v_0, v_0),$$ for all $h\in \widetilde{K}$. Taking $h_0 \in \widetilde{K}$ such that $(\tilde{\psi}^{*}_{\widetilde{K}})^2(h_0) \neq 1,$ it follows that $v_0$ is an isotropic vector. Similarly, $\rho(\tilde{s})v_0$ is also an isotropic vector. Also, it is clear that  $\{v_{0}, \rho(\tilde{s})v_{0}\}$ is linearly independent. Consider the subspace $W$ of $V$ spanned by the vectors $v_{0}$ and $ \rho(\tilde{s})v_{0}$. It is easy to see that the restriction of $(\, , \,)$ to $W \times W$ is  non-degenerate. Suppose that $(\rho(\tilde{s})v_0, w) = 0$ for all $w \in W$. 
Since $(\,, \,): V \times V \to \C$ is non-degenerate and $\rho$ is ${\widetilde{K}}$-semi-simple, there exists an irreducible $\widetilde{K}$-invariant subspace $W'$ of $V$ such that $W' \cap W = \{0\}$ and $( \rho(\tilde{s})v_0 \,,  \, v) \neq 0$ for some $0 \neq v \in W'.$   For $x \in W',$ define $b_x: \langle \rho(\tilde{s}) v_0 \rangle \to \C$ as $b_x(y) = (y, x).$   The map $b: W' \to \langle \rho(\tilde{s}) v_0 \rangle^{\vee}$ defined by $x \mapsto b_x$ is non-zero and  $b \in \Hom_{\widetilde{K}}(\rho|_{W'}, \tilde{\psi}^{*}_{\widetilde{K}}).$ By Schur's lemma, $\rho|_{W'} \cong \tilde{\psi}^{*}_{\widetilde{K}}$ as $\widetilde{K}$-representations. This implies that the character $\tilde{\psi}^{*}_{\widetilde{K}}$ occurs in $\rho|_{\widetilde{K}}$ with multiplicity strictly greater than one. This is a contradiction. Thus $W$ is a non-degenerate subspace of $V,$ and we have $(\rho(\tilde{s})v_{0}, v_{0})\neq 0.$ \\

\item[b)] Suppose that $\tilde{\psi}^{*}_{\widetilde{K}} = (\tilde{\psi}^{*}_{\widetilde{K}})^{-1}$. Then there exists $ \alpha \in \C^{\times}$ such that $\rho(\tilde{s}) v_0 = \alpha v_0.$ Hence, $W$ is a one dimensional subspace of $V$ spanned by $v_0.$  In this case, one can show that $W$ is a non-degenerate subspace of $V$. Indeed, if $(v_0, v_0) =0,$ then as in a) we can show that $\tilde{\psi}^{*}_{\widetilde{K}}$ occurs in $\rho|_{\widetilde{K}}$ with multiplicity strictly greater than one, which is not possible. Hence, we get $$(\rho(\tilde{s})v_0, v_0) \neq 0.$$
\end{enumerate}

The result follows by using $(\, , \, )$ is $\widetilde{G}$-invariant and $\tilde{s}^{2} =1.$ Indeed, 
\begin{align*}
(v_{0}, \rho(\tilde{s})v_{0}) &= (\rho(\tilde{s})v_{0}, \rho(\tilde{s}^{2})v_{0})\\
&= \omega_{\rho}(\tilde{s}^{2})(\rho(\tilde{s})v_{0}, v_{0})\\
&= \varepsilon{(\rho)}(\rho(\tilde{s})v_{0}, v_{0}).
\end{align*}

\def\cprime{$'$}
\providecommand{\bysame}{\leavevmode\hbox to3em{\hrulefill}\thinspace}
\providecommand{\MR}{\relax\ifhmode\unskip\space\fi MR }
\providecommand{\MRhref}[2]{%
  \href{http://www.ams.org/mathscinet-getitem?mr=#1}{#2}
}
\providecommand{\href}[2]{#2}


\begin{thebibliography}{10}

\bibitem{I-K-S-V}
Ila Ahmad, Kumar Balasubramanian, Sanjeev Kumar~Pandey, and Varsha Vasudevan, \emph{Self-dual representations of $\widetilde{\rm SL}(2)$}, under review, 
\url{https://www.researchgate.net/publication/391565912}, (2025).

\bibitem{Kum[1]}
Kumar Balasubramanian, \emph{Self-dual representations with vectors fixed under an {I}wahori subgroup}, J. Algebra \textbf{394} (2013), 207--220. \MR{3092718}

\bibitem{Kum[2]}
\bysame, \emph{Self-dual representations of {${\rm SL}(n,F)$}}, Proc. Amer. Math. Soc. \textbf{144} (2016), no.~1, 435--444. \MR{3415609}

\bibitem{Kum[3]}
\bysame, \emph{A note on self-dual representations of {${\rm Sp}(4,F)$}}, J. Number Theory \textbf{199} (2019), 110--125. \MR{3926190}

\bibitem{Kumar-Ajit}
Kumar Balasubramanian and Ajit Bhand, \emph{Dualizing involutions on the metaplectic {${\rm GL}(2)$}}, J. Pure Appl. Algebra \textbf{225} (2021), no.~1, Paper No. 106479, 15. \MR{4116822}

\bibitem{Gelbart-Howe-Shapiro}
Stephen Gelbart, Roger Howe, and Ilya Piatetski-Shapiro, \emph{Uniqueness and existence of {W}hittaker models for the metaplectic group}, Israel J. Math. \textbf{34} (1979), no.~1-2, 21--37. \MR{571393}

\bibitem{Gel}
Stephen~S. Gelbart, \emph{Weil's representation and the spectrum of the metaplectic group}, Lecture Notes in Mathematics, Vol. 530, Springer-Verlag, Berlin-New York, 1976. \MR{0424695}

\bibitem{Gow[2]}
R.~Gow, \emph{Real representations of the finite orthogonal and symplectic groups of odd characteristic}, J. Algebra \textbf{96} (1985), no.~1, 249--274. \MR{808851 (87b:20015)}

\bibitem{KazPat[2]}
D.~A. Kazhdan and S.~J. Patterson, \emph{Metaplectic forms}, Inst. Hautes \'{E}tudes Sci. Publ. Math. (1984), no.~59, 35--142. \MR{743816}

\bibitem{Kub}
Tomio Kubota, \emph{On automorphic functions and the reciprocity law in a number field}, Lectures in Mathematics, Department of Mathematics, Kyoto University, No. 2, Kinokuniya Book-Store Co., Ltd., Tokyo, 1969. \MR{0255490}

\bibitem{Mac}
George~W. Mackey, \emph{Les ensembles bor\'{e}liens et les extensions des groupes}, J. Math. Pures Appl. (9) \textbf{36} (1957), 171--178. \MR{0089998}

\bibitem{Shiv-Dipendra}
Shiv Prakash~Patel and Dipendra Prasad, \emph{Multiplicity formula for restriction of representations of {$\widetilde{{\rm GL}_2}(F)$} to {$\widetilde{{\rm SL}_2}(F)$}}, Proc. Amer. Math. Soc. \textbf{144} (2016), no.~2, 903--908. \MR{3430864}

\bibitem{Pra[1]}
D.~Prasad, \emph{On the self-dual representations of finite groups of {L}ie type}, J. Algebra \textbf{210} (1998), no.~1, 298--310. \MR{1656426 (2000a:20025)}

\bibitem{Pra[2]}
\bysame, \emph{On the self-dual representations of a {$p$}-adic group}, Internat. Math. Res. Notices (1999), no.~8, 443--452. \MR{1687319 (2000d:22019)}

\bibitem{Rod}
F.~Rodier, \emph{Mod\`ele de {W}hittaker et caract\`eres de repr\'esentations}, Non-commutative harmonic analysis ({A}ctes {C}olloq., {M}arseille-{L}uminy, 1974), Springer, Berlin, 1975, pp.~151--171. Lecture Notes in Math., Vol. 466. \MR{0393355 (52 \#14165)}

\bibitem{Ser}
J.-P. Serre, \emph{A course in arithmetic}, Springer-Verlag, New York-Heidelberg, 1973, Translated from the French, Graduate Texts in Mathematics, No. 7. \MR{0344216}

\bibitem{Shalika}
J.~A. Shalika, \emph{The multiplicity one theorem for {${\rm GL}\sb{n}$}}, Ann. of Math. (2) \textbf{100} (1974), 171--193. \MR{348047}

\bibitem{Szpruch}
Dani Szpruch, \emph{Uniqueness of {W}hittaker model for the metaplectic group}, Pacific J. Math. \textbf{232} (2007), no.~2, 453--469. \MR{2366363}

\end{thebibliography}
\end{document}